\documentclass[11pt]{amsart} 

\usepackage{marvosym}
\usepackage{amsmath}
\usepackage{amssymb}
\usepackage{amsthm}
\usepackage{color}
\usepackage{graphicx}
\usepackage{pst-all}
\usepackage{pb-diagram}
\usepackage{stmaryrd }
\usepackage{url}
\usepackage{bm}

\usepackage[utf8]{inputenc}
\usepackage{enumitem}
\usepackage{enumitem}
\usepackage[T1]{fontenc}
\usepackage{verbatim}
\usepackage{tikz}
\usepackage{pgfplots}
\usepackage{caption} 
\usepackage{xcolor}
\usepackage[colorlinks=true,citecolor=blue,urlcolor=blue,linkcolor=blue]{hyperref}

\usepackage{hyperref}
\hypersetup{
   colorlinks,
   citecolor=red,
   filecolor=black,
   linkcolor=blue,
   urlcolor=black
 }%

\newtheorem{prop}{Proposition}[section]
\newtheorem{lema}[prop]{Lemma}
\newtheorem{statement}[prop]{Statement}
\newtheorem{teor}[prop]{Theorem}
\newtheorem{fact}[prop]{Fact}
\newtheorem{obs}[prop]{Observation}
\newtheorem{preg}[prop]{Question}
\newtheorem{corol}[prop]{Corollary}
\newtheorem{conj}[prop]{Conjecture}

\theoremstyle{definition}
\newtheorem{ejem}[prop]{Example}
\newtheorem{rmk}[prop]{Remark}
\newtheorem{const}[prop]{Construction}
\newtheorem{definicion}[prop]{Definition}

\def\Ind#1#2{#1\setbox0=\hbox{$#1x$}\kern\wd0\hbox to 0pt{\hss$#1\mid$\hss}     
\lower.9\ht0\hbox to 0pt{\hss$#1\smile$\hss}\kern\wd0}
\def\Notind#1#2{#1\setbox0=\hbox{$#1x$}\kern\wd0\hbox to 0pt{\mathchardef
\nn=12854\hss$#1\nn$\kern1.4\wd0\hss}\hbox to
0pt{\hss$#1\mid$\hss}\lower.9\ht0 \hbox to
0pt{\hss$#1\smile$\hss}\kern\wd0}

\newcommand{\bp}{\begin{prop}}
\newcommand{\ep}{\end{prop}}
\newcommand{\bd}{\begin{definicion}}
\newcommand{\ed}{\end{definicion}}
\newcommand{\bej}{\begin{ejem}}
\newcommand{\eej}{\end{ejem}}
\newcommand{\bl}{\begin{lema}}
\newcommand{\el}{\end{lema}}
\newcommand{\bh}{\begin{fact}}
\newcommand{\eh}{\end{fact}}
\newcommand{\bpreg}{\begin{preg}}
\newcommand{\epreg}{\end{preg}}
\newcommand{\bo}{\begin{obs}}
\newcommand{\eo}{\end{obs}}
\newcommand{\bcon}{\begin{conj}}
\newcommand{\econ}{\end{conj}}
\newcommand{\brmk}{\begin{rmk}}
\newcommand{\ermk}{\end{rmk}}
\newcommand{\bc}{\begin{corol}}
\newcommand{\ec}{\end{corol}}
\newcommand{\bconst}{\begin{const}}
\newcommand{\econst}{\end{const}}
\newcommand{\bdem}{\begin{proof}}
\newcommand{\edem}{\end{proof}}
\newcommand{\benum}{\begin{enumerate}}
\newcommand{\eenum}{\end{enumerate}}
\newcommand{\bitem}{\begin{itemize}}
\newcommand{\eitem}{\end{itemize}}
\newcommand{\be}{\begin{ejem}}
\newcommand{\ee}{\end{ejem}}
\newcommand{\bt}{\begin{teor}}
\newcommand{\et}{\end{teor}}

\newcommand{\Le}{\mathcal{L}}

\newcommand{\Trr}{\mathcal{T}_r}
\newcommand{\Tinf}{\mathcal{T}_\infty}

\def\bigcupdot{\mathop{\hbox to 0pt{\hskip.43em$\dot{\ }$\hss}\bigcup}}

\definecolor{electricindigo}{rgb}{0.44, 0.0, 1.0}
\definecolor{ao(english)}{rgb}{0.0, 0.5, 0.0}
\definecolor{dunkelmagenta}{rgb}{.7, 0, 0}
\definecolor{orange}{rgb}{0.6,0.2,0}

\title{A short note on the pseudofiniteness of regular graphs}
\author{Dar\'io Garc\'ia}
\date{}
\address{Dar\'io Garc\'ia  \\
Departamento de Matem\'aticas \\
Universidad de los Andes \\
Carrera 1 No. 18A-10, Bogot\'a D.C.}
\email{da.garcia268@uniandes.edu.co}

\begin{document}
\begin{abstract} We study the pseudofiniteness of infinite regular graphs, motivated by recent assertions in the literature concerning their model-theoretic properties. We construct a connected countably infinite $3$-regular graph that is not pseudofinite, and extend the construction to $r$-regular graphs for every integer $r\geq 3$. Our examples are based on a combinatorial arrangement of triangles and other finite configurations whose definable incidence relations yield incompatible counting conditions in finite graphs. These results provide counterexamples to assertions of Markhabatov and Sudoplatov in \cite{Markhabatov-Sudoplatov} concerning infinite regular graphs, and show that regularity does not guarantee pseudofiniteness.
\end{abstract}

\maketitle

\section{Introduction}

An infinite structure $\mathcal M$ in a language $\mathcal L$ is said to be
\emph{pseudofinite} if every $\mathcal L$-sentence true in $\mathcal M$
has a finite model, or equivalently, if $\mathcal M$ is elementarily
equivalent to a non-principal ultraproduct of finite structures. The
study of pseudofinite structures provides a natural connection between
model theory and finite combinatorics, allowing one to investigate
infinite structures through their finite approximations and, sometimes, obtaining combinatorial results about classes of finite structures by studying their possible ultraproducts (see \cite{Tao-ExpandingPolynomials}, \cite{Hrushovski-StableGroupTheory}, \cite{Goldbring-Ultrafilters} for examples of such results).\\

In this note, we will restrict our attention to \emph{infinite graphs}, which are infinite structures with a binary relation $E$ that is irreflexive and symmetric. The best-known example of a pseudofinite graph is the countable random graph, whose pseudofiniteness follows from the classical extension axioms and the fact that they hold asymptotically almost surely in finite random graphs (see \cite[Section~2.4]{Marker-ModelTheory}), but it can also be shown using results of Bollobás and Thomason (cf. Theorem 10 in
Ch. XIII.2 of \cite{Bollobas-RandomGraphs}) that every infinite ultraproduct of Paley graphs $\{P_q:q\equiv 1 \pmod{4}\}$ satisfies the theory of the random graph. Other well-known examples of pseudofinite graphs include the generic limits $\mathcal{M}_\alpha$ ($\alpha\in (0,1)\setminus \mathbb{Q}$) obtained as the \emph{ab-initio} construction of Hrushovski from the class $\mathcal{C}_\alpha$ of finite graphs $G$ satisfying $\delta_\alpha(A):=|A|-\alpha|E(A)|\geq 0$ for every finite subset $A$ of $G$. (see \cite{Wagner-RelationalStructures} and \cite{Baldwin-Shelah} for further details on this example). Notably, it is still not known whether the generic triangle-free graph is pseudofinite \cite{Cherlin-TwoProblems}.\\

More recently, attention has been given to the pseudofiniteness of
graphs arising from geometric and combinatorial constructions. In
\cite{Garcia-Robles}, the authors showed that the theories $\Trr$ of the
infinite $r$-regular tree (for $r\geq 2$) and $\Tinf$ of the
everywhere-infinite forest are pseudofinite. In both cases, their
pseudofiniteness is witnessed by suitable sequences of finite regular
graphs whose girth tends to infinity. Moreover, these theories can be
realized as ultraproducts of polynomial exact classes of graphs,
allowing a description of non-standard cardinalities of definable sets.\\

In a recent preprint, Martinez Lockhart \cite{Martinez-Lockhart}
established the pseudofiniteness of the Farey graph using finite
triangulations of orientable surfaces of higher genus, based on work of Khangleshlaghi and Tent \cite{Khangheshlaghi-Tent-MT-FareyGraph}. This provides
another example of a pseudofinite graph arising from a different
geometric setting.\\

Nevertheless, not every infinite graph is pseudofinite, even among
graphs with relatively simple combinatorial properties. For instance,
consider the infinite tree RT$_3$ with a distinguished vertex of degree $3$
and all other vertices of degree $4$. It satisfies a first-order
sentence asserting that exactly one vertex has degree $3$, while every
other vertex has degree $4$. No nonempty finite graph can satisfy this
sentence, since the sum of its vertex degrees would be odd, which contradicts the handshaking lemma. Thus, the pseudofiniteness of a graph cannot be guaranteed simply by the absence of cycles.\\

One may wonder whether there is a connection between basic combinatorial properties of the graphs and their pseudofiniteness. In this direction, Markhabatov and Sudoplatov
\cite{Markhabatov-Sudoplatov} studied approximations of regular graphs
and stated that every infinite regular graph is pseudofinite and
homogeneous. The purpose of the present note is to clarify the scope
of these assertions and to provide counterexamples showing that
neither conclusion holds in full generality. The failure of
homogeneity can already be observed in infinite regular trees: two
pairs of non-adjacent vertices can induce isomorphic subgraphs without
belonging to the same orbit under the automorphism group. The
assertion concerning pseudofiniteness requires a different argument.\\

The main result of this note is that, for every integer $r\geq 3$, there exists a
countably infinite $r$-regular graph $D_r$ which is not pseudofinite.
The construction arranges finite configurations of vertices into
definable families (triangles and wedges) whose incidence relations impose incompatible counting conditions on finite graphs. More precisely, although the
resulting infinite graph is $r$-regular, there are correspondences between definable sets that enforce contradictory cardinality equations in any finite model of an appropriate first-order sentence that holds in $\mathcal{D}_r$. This gives a direct obstruction to pseudofiniteness, as the resulting structure would not satisfy \emph{correspondence-unimodularity} for definable sets (cf. \cite{Garcia-Wagner-Unimodularity}).\\

\subsection*{Acknowledgements} I would like to thank Tristram Bogart for carefully reading an earlier version of this manuscript and for his helpful comments and suggestions, which greatly improved the exposition of this note.


\section{Preliminaries and construction}

Let us start with some basic preliminary definitions on graphs. First, we work in the language of graphs $\Le=\{E\}$ consisting of a single binary relation symbol, and we will assume throughout this paper that every structure satisfies the \emph{theory of graphs} given by the sentence
\[\gamma\ \ :\ \ \forall x(\neg E(x,x))\wedge \forall x,y(E(x,y)\rightarrow E(y,x)).\]
We start with the following definitions, appearing on page 3 of \cite{Markhabatov-Sudoplatov}.

\bd A \emph{regular} graph is a graph
where each vertex has the same number of
neighbors. A regular graph with vertices of
degree $k$ is called a \emph{$k$-regular} graph or \emph{regular 
graph of degree $k$}.
\ed

\bd A graph $\Gamma=(G,R)$ is said to be homogeneous if, for $U,V\subseteq G$ the statement that $(U,R\upharpoonright_{U^2})\equiv (V,R\upharpoonright_{V^2})$ implies the existence of an automorphism of $\Gamma$ mapping $U$ to $V$. 
\ed

The following statement appears as Theorem 2 in \cite{Markhabatov-Sudoplatov}:

\begin{statement} For any infinite regular graph $\Gamma$ the following conditions are true:
\benum
\item $\Gamma$ is pseudofinite.
\item $\Gamma$ is homogeneous.
\eenum
\end{statement}

The main purpose of this short note is to give some examples clarifying the results appearing in \cite{Markhabatov-Sudoplatov} (and later cited in \cite{Markhabatov-Baissalov}). Namely, we will show that both conditions in the statement above are false.\\

One can see immediately that part (2) is false. For instance, the infinite $3$-regular tree (acyclic graph) $\Gamma_3$ provides an example of an infinite regular graph that is not homogeneous: if $U=\{a_1,b_1\}$ is a pair of vertices at distance $2$ and $V=\{a_2,b_2\}$ are two vertices at distance $3$, then we have $(U,R\upharpoonright_{U^2})\equiv (V,R\upharpoonright_{V^2})$ (as they are simply two vertices that are not connected by an edge), but there is no automorphism of $\Gamma_3$ that maps $U$ into $V$. Notice that by Theorem 3.7 in \cite{Garcia-Robles}, $\Gamma_3$ is a pseudofinite graph.\\ 

In \cite[Theorem 1]{Markhabatov-Sudoplatov}, the authors claim that every infinite $r$-regular graph is pseudofinite. While their arguments correctly establish the result for $r=0,1,2$, the inductive proof proposed for the general case contains a gap. In Proposition \ref{prop:D3notPSF}, we show that the statement does not hold in general by constructing an infinite $3$-regular graph that is not pseudofinite. Furthermore, in Corollary \ref{cor:DrnotPSF}, we show that our construction can be easily extended to obtain examples of infinite $r$-regular graphs that are not pseudofinite, for every $r\geq 3$.\\

The cases $r=0,1$ are clearly pseudofinite, as any infinite $1$-regular graph will be an infinite collection of disconnected edges, while a $0$-regular graph is just a collection of vertices without edges. The result also holds for infinite $2$-regular graphs, as the following proposition shows:

\bp If $\mathcal{G}$ is an infinite $2$-regular graph, then $\mathcal{G}$ is pseudofinite.
\ep 
\bdem[Sketch of the proof] By Löwenheim-Skolem, let $\mathcal{G}_0$ be a countable graph that is $2$-regular and elementarily equivalent to $\mathcal{G}$. Then, we can write $\mathcal{G}_0$ as a disjoint union of finite cycles $C_n$ together with a (possibly empty) collection of \emph{$\mathbb{Z}$-chains}, which are sequences of vertices of the form $C_\infty=\{a_n:n\in\mathbb{Z}\}$ with edge relations given by $E(C)=\{(a_i,a_j):|i-j|=1\}$.\\

By a simple argument using Ehrenfeucht-Fraïssé games, one can show that the theory of $\mathcal{G}_0$ is completely determined by knowing how many cycles of each $C_n$ appear (either a fixed number $k_n$, or infinitely many), together with knowing whether there is a bound $N$ on the length of the finite cycles present in $\mathcal{G}_0$. If such a bound does not exists, it will ensure the presence $\mathbb{Z}$-chains in saturated models of $\operatorname{Th}(\mathcal{G}_0)$.\\

The $\mathbb{Z}$-chains are approximated by an ultraproduct of finite cycles $\{C_m:m<\omega\}$, so we can inductively construct the finite graphs $\{G_m:m<\omega\}$ such that each $G_m$ contains either $m$ or $k_n$ copies of $C_n$ for every $n\leq m$, together with a cycle $C_m$ if a saturated model of $\operatorname{Th}(\mathcal{G}_0)$ contains any $\mathbb{Z}$-chains. Any infinite ultraproduct $\prod_{\mathcal{U}}G_m$ of the finite graphs $G_m$ will contain the right number of copies of each cycle of $C_n$, together with some $\mathbb{Z}$-chains if there is no bound $N$, and this ultraproduct will be a model of $\operatorname{Th}(\mathcal{G}_0)$, showing that $\mathcal{G}_0\equiv \mathcal{G}$ is pseudofinite.
\edem

We will now start the construction of an infinite $3$-regular graph $\mathcal{D}_3$ that is not pseudofinite. This graph will be constructed as an increasing union of finite graphs $\{G_n:n<\omega\}$, so that the set of vertices of $\mathcal{D}_3$ consists of two parts $R=\{a_n,b_n,c_n:n<\omega\}$ and $S=\{a'_n,b'_n,c'_n:n<\omega\}$. The part $R$ contains only the \emph{triangles} $\{T_n:=(a_n,b_n),(b_n,c_n),(c_n,a_n):n<\omega\}$, while the part $S$ contains only the \emph{wedges} $\{W_n=\{(a'_n,b'_n),(a'_n,c'_n)\}:n<\omega\}$. The rest of the edges will go from vertices in $R$ to vertices in $S$, so that $\mathcal{D}_3$ will be a $3$-regular countable graph, without additional cycles apart from the triangles $T_n$. In the following pages we present the explicit details of the construction of $\mathcal{D}_3$.

\bd We define a \emph{wedge} to be a graph $W$ consisting of three distinct vertices $a,b,c$ and edges $E(W)=\{(a,b),(b,a),(a,c),(c,a)\}$, and in this configuration we say that $a$ is the \emph{wedge-point} of $W$.
\ed

\bl \label{Lemma:construction-D3} There is an increasing sequence of finite graphs $\{G_n:n<\omega\}$ satisfying the following:

\benum
\item[(a)] $V(\mathcal{D}_3)\supseteq V(G_n)\supseteq \{a_k,b_k,c_k,a'_k,b'_k,c'_k:k\leq n\}$.\\
\item[(b)] The triangles $\{T_k:k\leq n\}$ and the wedges $\{W_k:k\leq n\}$ are contained in the edges of $G_n$.\\
\item[(c)] Each of the vertices in the set $\{a_k,b_k,c_k,a'_k,b'_k,c'_k:k\leq n\}$ has degree $3$ in $G_n$.\\
\item[(d)] The other edges in $G_n$ are of the form $(a_s,a'_t),(b_s,b'_t)$ or $(c_s,c'_t)$ for some indices $s,t<\omega$.\\
\item[(e)] $G_n$ does not contain cycles apart from the triangles $\{T_k:k\leq n\}$.\\
\item[(f)] For every $k>n$, at most one of the vertices $a_k,b_k,c_k,a'_k,b'_k,c'_k$ belongs to $V(G_n)$, and any such vertex has degree $1$ in $G_n$.
\eenum
\el
\bdem We will construct the sequence inductively, starting with $G_0$. The vertex set of $G_0$ will be $\{a_0,b_0,c_0,a'_0,b'_0,c'_0\}\cup \{a_1',a_2,b_3',c_4',b_5,b_6,c_7,c_8\},$ and the edge set contains the triangle $T_0$, the wedge $W_0$, and the edges \[E_0'=\{(a_0,a'_1),(a_2,a_0'),(b_0,b'_3),(c_0,c'_4),(b'_0,b_5),(b'_0,b_6),(c'_0,c_7),(c'_0,c_8)\}.\]
Observe that $E_0'$ adds one more edge to each $b_0,c_0$, and two more edges to each of the vertices $b'_0$ and $c'_0$, so that all these vertices have degree 3. Moreover, by the choice of edges and new vertices, one can check directly that conditions (a)-(f) hold for $n=0$.\\

\begin{center}
\begin{figure}[h!]
\begin{tikzpicture}[scale=0.85,every node/.style={font=\scriptsize}]


\draw [violet,line width=0.4mm] (0.4+2.25*0,3.4)--(0.4+2.25*1,-0.2);
\draw [violet,line width=0.4mm] (0.4+2.25*2,3.4+0.5)--(0.4+2.25*0,0.6);
\draw [violet,line width=0.4mm] (0+2.25*0,4)--(2.25*3,0-0.8);
\draw [violet,line width=0.4mm] (0+2.25*5,4)--(2.25*0,0);
\draw [violet,line width=0.4mm] (0+2.25*6,4+0.2)--(2.25*0,0);

\draw [violet,line width=0.4mm] (0.8+2.25*0,4)--(0.8+2.25*4,0);
\draw [violet,line width=0.4mm] (0.8+2.25*7,3.5)--(0.8+2.25*0,0);
\draw [violet,line width=0.4mm] (0.8+2.25*8,3-0.2)--(0.8+2.25*0,0);

\draw [blue,line width=0.4mm] (0.4,3.4)--(0,4)--(0.8,4)--cycle;


\foreach \i in {1,2,3,4}
    {
    \draw [blue,line width=0.4mm,dashed] (0.4+2.25*\i,3.4+0.5)--(0+2.25*\i,4+0.5)--(0.8+2.25*\i,4+0.5)--cycle;
    
    \fill [red] (0.4+2.25*\i,3.4+0.5) circle (2pt); 
    \fill [red] (0+2.25*\i,4+0.5) circle (2pt); 
    \fill [red] (0.8+2.25*\i,4+0.5) circle (2pt); 

    \draw (0.4+2.25*\i,3.1+0.5) node {$a_{\i}$};
    \draw (-0.3+2.25*\i,4+0.5) node {$b_{\i}$};
    \draw (1.1+2.25*\i,4+0.5) node {$c_{\i}$};

    }

\draw [blue,line width=0.4mm,dashed] (0.4+2.25*5,3.4)--(0+2.25*5,4)--(0.8+2.25*5,4)--cycle;
    
    \fill [red] (0.4+2.25*5,3.4) circle (2pt); 
    \fill [red] (0+2.25*5,4) circle (2pt); 
    \fill [red] (0.8+2.25*5,4) circle (2pt); 

    \draw (0.4+2.25*5,3.1) node {$a_{5}$};
    \draw (-0.3+2.25*5,4.2) node {$b_{5}$};
    \draw (1.1+2.25*5,4.2) node {$c_{5}$};

\draw [blue,line width=0.4mm,dashed] (0.4+2.25*6,3.4+0.2)--(0+2.25*6,4+0.2)--(0.8+2.25*6,4+0.2)--cycle;
    
    \fill [red] (0.4+2.25*6,3.4+0.2) circle (2pt); 
    \fill [red] (0+2.25*6,4+0.2) circle (2pt); 
    \fill [red] (0.8+2.25*6,4+0.2) circle (2pt); 

    \draw (0.4+2.25*6,3.1+0.2) node {$a_{6}$};
    \draw (-0.3+2.25*6,4+0.4) node {$b_{6}$};
    \draw (1.1+2.25*6,4+0.4) node {$c_{6}$};

\draw [blue,line width=0.4mm,dashed] (0.4+2.25*7,2.9)--(0+2.25*7,3.5)--(0.8+2.25*7,3.5)--cycle;
    
    \fill [red] (0.4+2.25*7,3.4-0.5) circle (2pt); 
    \fill [red] (0+2.25*7,4-0.5) circle (2pt); 
    \fill [red] (0.8+2.25*7,4-0.5) circle (2pt); 

    \draw (0.4+2.25*7,3.1-0.5) node {$a_{7}$};
    \draw (-0.3+2.25*7,4-0.5) node {$b_{7}$};
    \draw (1.1+2.25*7,4-0.5) node {$c_{7}$};

\draw [blue,line width=0.4mm,dashed] (0.4+2.25*8,3.4-1.2)--(0+2.25*8,4-1.2)--(0.8+2.25*8,4-1.2)--cycle;
    
    \fill [red] (0.4+2.25*8,3.4-1.2) circle (2pt); 
    \fill [red] (0+2.25*8,4-1.2) circle (2pt); 
    \fill [red] (0.8+2.25*8,4-1.2) circle (2pt); 

    \draw (0.4+2.25*8,3.1-1.2) node {$a_{8}$};
    \draw (-0.3+2.25*8,4-1.2) node {$b_{8}$};
    \draw (1.1+2.25*8,4-1.2) node {$c_{8}$};  

\fill [red] (0.4+2.25*0,3.4) circle (2pt); 
    \fill [red] (0+2.25*0,4) circle (2pt); 
    \fill [red] (0.8+2.25*0,4) circle (2pt); 

    \draw (0.4+2.25*0,3.1) node {$a_{0}$};
    \draw (-0.3+2.25*0,4) node {$b_{0}$};
    \draw (1.1+2.25*0,4) node {$c_{0}$};


\draw [blue,line width=0.4mm] (0,0)--(0.4,0.6)--(0.8,0);

\foreach \i in {4,...,8}
    {
    \draw [blue,line width=0.4mm,dashed] (2.25*\i,0)--(0.4+2.25*\i,0.6)--(0.8+2.25*\i,0);
    }

\draw [blue,line width=0.4mm,dashed] (2.25*1,-0.8)--(0.4+2.25*1,-0.2)--(0.8+2.25*1,-0.8);

\draw [blue,line width=0.4mm,dashed] (2.25*2,-0.8)--(0.4+2.25*2,-0.2)--(0.8+2.25*2,-0.8);

\foreach \i in {4,5,6,7,8}
    {
    \fill [red] (0.4+2.25*\i,0.6) circle (2pt); 
    \fill [red] (2.25*\i,0) circle (2pt); 
    \fill [red] (0.8+2.25*\i,0) circle (2pt); 

    \draw (0.4+2.25*\i,0.9) node {$a'_{\i}$};
    \draw (-0.3+2.25*\i,0) node {$b'_{\i}$};
    \draw (1.1+2.25*\i,0) node {$c'_{\i}$};

    }

\draw [blue,line width=0.4mm,dashed] (2.25*3,0-0.8)--(0.4+2.25*3,0.6-0.8)--(0.8+2.25*3,0-0.8);
    \fill [red] (0.4+2.25*3,0.6-0.8) circle (2pt); 
    \fill [red] (2.25*3,0-0.8) circle (2pt); 
    \fill [red] (0.8+2.25*3,0-0.8) circle (2pt); 

    \draw (0.4+2.25*3,0.9-0.8) node {$a'_{3}$};
    \draw (-0.3+2.25*3,0-0.9) node {$b'_{3}$};
    \draw (1.1+2.25*3,0-0.9) node {$c'_{3}$};
    
\fill [red] (0.4+2.25*0,0.6) circle (2pt); 
\fill [red] (2.25*0,0) circle (2pt); 
\fill [red] (0.8+2.25*0,0) circle (2pt); 

\draw (0.4+2.25*0,0.9) node {$a'_{0}$};
\draw (-0.3+2.25*0,0) node {$b'_{0}$};
\draw (1.1+2.25*0,-0.3) node {$c'_{0}$};

\fill [red] (0.4+2.25*1,-0.2) circle (2pt); 
\fill [red] (2.25*1,-0.8) circle (2pt); 
\fill [red] (0.8+2.25*1,-0.8) circle (2pt); 

\draw (0.6+2.25*1,0) node {$a'_{1}$};
\draw (-0.3+2.25*1,-0.8) node {$b'_{1}$};
\draw (1.1+2.25*1,-0.8) node {$c'_{1}$};

\fill [red] (0.4+2.25*2,-0.2) circle (2pt); 
\fill [red] (2.25*2,-0.8) circle (2pt); 
\fill [red] (0.8+2.25*2,-0.8) circle (2pt); 

\draw (0.4+2.25*2,0.1) node {$a'_{2}$};
\draw (-0.3+2.25*2,-0.8) node {$b'_{2}$};
\draw (1.1+2.25*2,-0.8) node {$c'_{2}$};

\end{tikzpicture}
\caption{Here we show the graph $G_0$. The dashed lines indicate edges that do not belong to $G_0$, but will eventually appear in some $G_n$.} 
\end{figure}
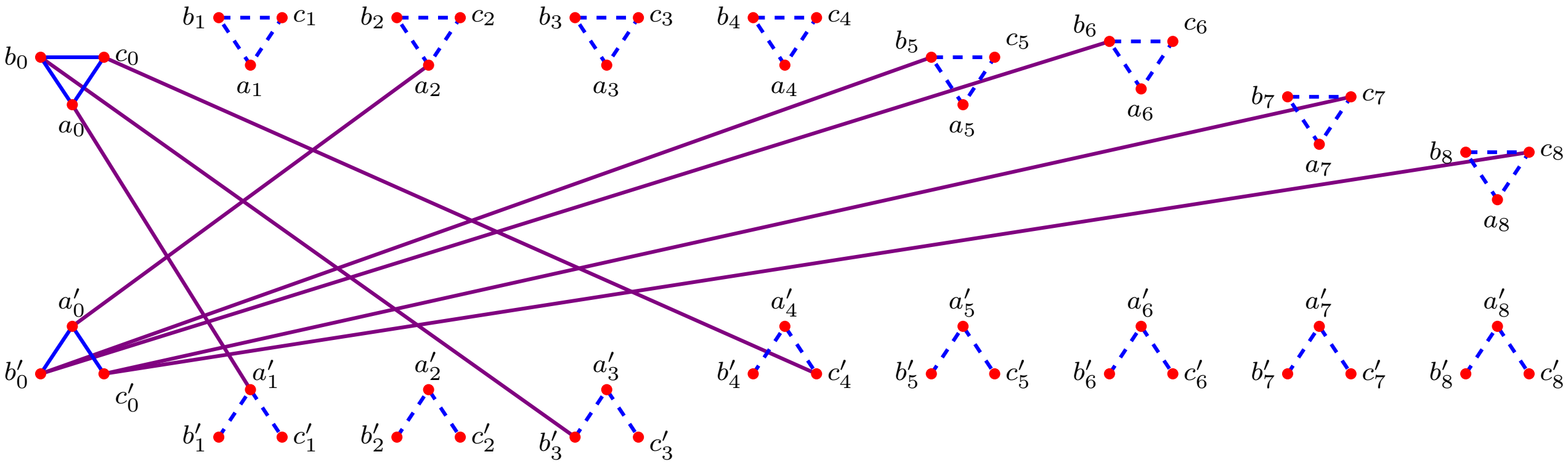
\end{center}

Now we move to the inductive step, so let us assume that we have constructed $G_n$ satisfying properties (a)-(f). Let us consider the elements $a_{n+1},b_{n+1},c_{n+1},a'_{n+1},b'_{n+1},c'_{n+1}$, which we want to be included in the vertex set of $G_{n+1}$. We will construct graphs $G_n\subseteq H^0_{n+1}\subseteq H^1_{n+1}\subseteq H^2_{n+1}\subseteq H^3_{n+1}\subseteq H^4_{n+1}\subseteq H^5_{n+1}\subseteq H^6_{n+1}=G_{n+1}$.\\

To start, we add the triangle $T_{n+1}$ and the wedge $W_{n+1}$ to $G_n$, obtaining the graph $H^0_{n+1}$. By condition (f), at most one of the six vertices with index $n+1$ belongs to $V(G_n)$. Consequently, adding the triangle $T_{n+1}$ and the wedge $W_{n+1}$ to $G_n$ cannot introduce any new cycle other than $T_{n+1}$ itself. From here, we proceed by cases:\\

If $a_{n+1}\in V(G_n)$, then there must be some vertex $a'_k$ with $k\leq n$ such that $(a_{n+1},a'_k)\in E(G_n)$. In this case, we do not add any further edge and put $H_{n+1}^1=H^0_{n+1}$. Otherwise, we choose the smallest index $t>{n+1}$ such that no vertex of the form $x_t$ or $x'_t$ appears in $V(G_n)$, and we add both the vertex $a'_t$ and the edge $(a_{n+1},a'_t)$ to the original graph $H^0_{n+1}$, to obtain the graph $H_{n+1}^1$. \\

Similarly, if $a'_{n+1}\in V(G_n)$, then there must be some vertex $a_k$ with $k\leq n$ such that $(a_k,a'_{n+1})\in E(G_n)$. In this case, we do not add any further edge and put $H_{n+1}^2=H_{n+1}^1$. Otherwise, we choose the smallest index $s>{n+1}$ such that no vertex of the form $x_s$ or $x'_s$ appears in $V(H^1_{n+1})$, and we add both the vertex $a_{s}$ and the edge $(a_{s},a'_{n+1})$ to the graph $H^{1}_{n+1}$, to obtain the graph $H_{n+1}^2$. \\ 

Now, if $b_{n+1}\in V(G_n)$, then there must be some vertex 
$b'_k$ with $k\leq n$ such that $(b_{n+1},b'_k)\in E(G_n)$. In this case, we do not add any further edge and put $H_{n+1}^3=H_{n+1}^2$. Otherwise, we choose the smallest index $t$ with $t>n+1$ such that no element of the form $x_t$ or $x'_t$ appears in $V(H^2_{n+1})$, and add both the vertex $b'_t$ and the edge $(b_{n+1},b'_t)$ to obtain the graph $H^3_{n+1}$.\\

Similarly, if $c_{n+1}\in V(G_n)$, then there must be some vertex $c'_k$ with $k\leq n$ such that $(c_{n+1},c'_k)\in E(G_n)$. In this case we put $H^4_{n+1}=H_{n+1}^3$. Otherwise, we choose the smallest index $t>n+1$ such that no element of the form $x_{t}$ or $x'_t$ appears in $V(H^3_{n+1})$, and add both the vertex $c'_t$ and the edge $(c_{n+1},c'_{t})$ to obtain the graph $H^4_{n+1}$. Up to this point, we already ensured that $\operatorname{deg}(b_{n+1})=\operatorname{deg}(c_{n+1})=3$.\\

Now, let $s_1<s_2$ be the smallest indices $s_1,s_2>n+1$ such that no element of the form $x_{s_\ell}$ or $x'_{s_\ell}$ appears in $H^4_{n+1}$, for $\ell=1,2$. If $b'_{n+1}\in V(G_n)$, then there is a vertex $b_k$ with  $k\leq n$ such that $(b_k,b'_{n+1})\in E(G_n)$. Hence, $b'_{n+1}$ already has degree two in $H^4_{n+1}$, so we add both the vertex $b_{s_1}$ and the edge $(b'_{n+1},b_{s_1})$ to obtain the graph $H^5_{n+1}$. Otherwise, we add the vertices $b_{s_1},b_{s_2}$ and the edges $(b_{s_1},b'_{n+1}),(b_{s_2},b'_{n+1})$ to obtain the graph $H^5_{n+1}$. \\

Similarly, let $s_1',s'_2$ be the smallest indices $s'_1,s_2'>n+1$ such that no element of the form $x_{s'_\ell}$ or $x'_{s'_\ell}$ appears in $H^5_{n+1}$, for $\ell=1,2$. If $c'_{n+1}\in V(G_n)$, then there is a vertex $c_k$ with  $k\leq n$ such that $(c_k,c'_{n+1})\in E(G_n)$. Hence, $c'_{n+1}$ already has degree two in $H^5_{n+1}$, so we add both the vertex $c_{s'_1}$ and the edge $(c'_{n+1},c_{s'_1})$ to obtain the graph $H^6_{n+1}=G_{n+1}$. Otherwise, we add the vertices $c_{s'_1},c_{s'_2}$ and the edges $(c'_{n+1},c_{s'_1}),(c'_{n+1},c_{s'_2})$ to obtain the graph $H^6_{n+1}=G_{n+1}$. With this, we have $\operatorname{deg}(b'_{n+1})=\operatorname{deg}(c'_{n+1})=3$.\\

Notice that in the step $H^0_{n+1}$ we ensured properties (a) and (b), and in the subsequent steps we made sure that every vertex $x_k$ or $x'_k$ with index $k\leq n+1$ has degree $3$ in $G_{n+1}$, thus witnessing condition (c). Furthermore, in the construction passing from $H_0^{n+1}$ to $H^6_{n+1}=G_{n+1}$ we only added edges of the form $(a_s,a_t'),(b_s,b'_t)$ or $(c_s,c'_t)$, which ensures (d), and the vertices with indices $s,t>n+1$ have degree $1$, ensuring (f). So, it only remains to show that $G_{n+1}$ does not contain cycles apart from the triangles $\{T_k:k\leq n+1\}$.\\

Suppose by induction hypothesis that $G_n$ does not contain cycles besides the triangles $\{T_k:k\leq n\}$. If $G_{n+1}$ contains a cycle $C$ apart from the triangles $T_0,\ldots,T_{n+1}$, there is at least one new edge in $E(G_{n+1})\setminus E(G_n)$ contained in $C$. Notice that in $G_{n+1}$, the new edges added in the steps from $H^0_{n+1}$ to $H^6_{n+1}$ connect a vertex from $\{a_{n+1},b_{n+1},c_{n+1},a'_{n+1},b'_{n+1},c'_{n+1}\}$ to new vertices that are not in $G_{n}$, and that will have degree 1 in $G_{n+1}$. Hence, these edges cannot be used to form a new cycle, and so the only new cycle appearing in $G_{n+1}$ and not in $G_n$ is the triangle $T_{n+1}$.

\edem

\bp \label{Prop:D3-properties} Let $\{G_n:n<\omega\}$ be an increasing sequence satisfying the conditions (a)-(e) described in Lemma \ref{Lemma:construction-D3}. We define $\displaystyle{\mathcal{D}_3=\bigcup_{n<\omega}G_n}$, and we show the following:
\benum
\item[(a)] $\mathcal{D}_3$ is a 3-regular countable graph. 
\item[(b)] The part $R=\{a_n,b_n,c_n:n<\omega\}$ is definable.
\item[(c)] $\mathcal{D}_3$ does not contain any cycles besides the triangles of the form $T_n=\{a_n,b_n,c_n:n<\omega\}$.
\eenum
\ep
\bdem Notice that the vertex set of $\mathcal{D}_3=\bigcup_{n<\omega}G_n$ consists precisely of the vertices \[\{a_n,b_n,c_n,a'_n,b'_n,c'_n:n<\omega\}.\] By Lemma \ref{Lemma:construction-D3}(c) we have that each of these vertices has degree $3$ in $G_k$, for $k\geq n$, so $\mathcal{D}_3$ is a 3-regular countable graph. Also, by Lemma \ref{Lemma:construction-D3}(e), the only cycles appearing in $\mathcal{D}_3$ are the triangles $\{T_n:n<\omega\}$, and so the part $R=\{a_n,b_n,c_n:n<\omega\}$ can be defined by the formula
\[\tau(x)\ \ :\ \ \exists y_1,y_2(E(x,y_1)\wedge E(x,y_2)\wedge E(y_1,y_2)),\]
which states that $x$ belongs to a triangle. Finally, part (c) follows directly from property (e) in Lemma \ref{Lemma:construction-D3}
\edem
\brmk Observe that the previous construction is somewhat flexible:  with the same idea, for any $r\geq 3$ we can construct a graph $\mathcal{D}_r$ that is $r$-regular (for $r\geq 3$) that can be separated into two parts, containing triangles and wedges respectively. It suffices to send the new edges sufficiently ahead in the construction and then taking the increasing union.
\ermk
\bp \label{prop:D3notPSF} The graph $\mathcal{D}_3$ is not pseudofinite.
\ep
\bdem To start, let us define formulas in three variables $T(x_1,x_2,x_3)$ and $W(x;y_1,y_2)$ stating that the triple $(x_1,x_2,x_3)$ forms a triangle and that $(x,y_1,y_2)$ forms the wedge $y_1-x-y_2$, respectively. \\

Namely, \begin{align*}
T(x_1,x_2,x_3)\,\ \ &:\ \ \,(x_1Ex_2\wedge x_1Ex_3\wedge x_2Ex_3),\\
W(x;y_1,y_2)\,\ \ \ &:\ \ \,(y_1\neq y_2)\wedge (xEy_1\wedge xEy_2\wedge \neg(y_1Ey_2)).
\end{align*}
Notice that the formula $W(a;b,c)$ does not define only the wedges $W_n$ present in $\mathcal{D}_3$, but simply the configuration $b-a-c$ for three different vertices.\\

Now, since $\mathcal{D}_3$ does not contain any triangle besides the triangles $T_n$, the set $R=\{a_n,b_n,c_n:n<\omega\}$ can be defined by the formula $\tau(x):\exists y_1,y_2(T(x,y_1,y_2))$, and so the $\neg\tau(x)$ defines the set $S=\{a_n',b_n',c_n':n<\omega\}$ in $\mathcal{D}_3$. Also, notice that the part $R$ contains only triangles, the part $S$ contains only wedges, and all other edges of $\mathcal{D}_3$ connect vertices from $R$ to vertices from $S$. These properties can be defined with the following sentence:
\begin{align*}
\chi\,:\,&\forall x(\tau(x)\to \exists x_1,x_2[\tau(x_1)\wedge \tau(x_2)\wedge T(x,x_1,x_2)\wedge \forall y((xEy\wedge y\neq x_1\wedge y\neq x_2)\to \neg\,\tau(y))])\\
&\wedge \forall y(\,\neg\,\tau(y) \to \exists u,v,w [\neg \tau(u)\wedge \neg \tau(v)\wedge \neg \tau(w) \wedge W(u;v,w)\wedge (y=u\vee y=v\vee y=w)\\
&\hspace{2cm}\wedge \forall z(\neg \tau(z)\wedge (z\neq u\wedge z\neq v\wedge z\neq w)\to (\neg E(u,z)\wedge \neg E(v,z)\wedge \neg E(w,z)))]).
\end{align*}

Furthermore, every triangle $T_n$ has a \emph{special vertex} $a_n$, which is the only one that is connected to a wedge-point of some wedge $W_m$. The set of special vertices in the triangles can be defined by the formula \[A(x)\,:\,\tau(x)\wedge \exists x',y_1',y_2'\,(W(x';y_1',y_2')\wedge \neg\,\tau(x')\wedge\neg\,\tau(y_1')\wedge\neg\,\tau(y_2')\wedge xEx').\]
Also, there is a formula defining the \emph{wedge-points} in the part $S$, given by
\[A'(x')\,:\,\neg\tau(x')\wedge \exists y_1',y_2'(\neg\,\tau(y_1')\wedge \neg\,\tau (y_2')\wedge W(x';y_1',y_2')).\]
Notice that the edges between the sets $\{a_n:n<\omega\}$ and $\{a'_m:m<\omega\}$ produce a bijection between the triangles in $R$ and the wedges in the part $S$ of the graph, which can be defined by the sentence:
\[\alpha\ \ :\ \ \forall x\,[(\,A(x)\to \exists !x'(A'(x')\wedge E(x,x')))]\wedge \forall x'[A'(x')\to \exists !x(A(x)\wedge E(x,x')) ].\]
Furthermore, notice that each of the vertices $b_n'$ is connected with two vertices in $R$ lying on different triangles. This property is definable, as we can write
\[\beta\ \ :\ \ \forall y[\ (\neg\tau(y)\wedge \neg A'(y))\to \exists x_1,x_2(\tau(x_1)\wedge \tau(x_2)\wedge W(y;x_1,x_2)\wedge \neg E(x_1,x_2))\ ].\]

So, we can consider now the sentence in the language of graphs given by:
\begin{align*}
\sigma\,\,:\,\,&\gamma\,\wedge\, \forall x\,\exists^{=3}y(E(x,y)) \wedge \exists x_1,x_2,x_3(T(x_1,x_2,x_3))\wedge \exists x,y_1,y_2(W(x;y_1,y_2)) \\
&\wedge \forall x (\tau(x)\to \exists!y[A(y)\wedge (x=y\vee E(x,y))])\wedge (\chi\wedge \alpha\wedge \beta)\ .
\end{align*}
Notice that by the construction in Lemma \ref{Lemma:construction-D3} and Proposition \ref{Prop:D3-properties}, $\mathcal{D}_3$ satisfies $\sigma$. 
Suppose now that there is a finite graph $H$ satisfying the sentence $\sigma$. Then $H$ is a $3$-regular graph that can be partitioned in two parts: a part $R^H$ containing triangles, a part $S^H$ containing wedges, and with all the other edges connecting vertices in $R^H$ with vertices in $S^H$. Let us denote by $t$ the number of triangles present in the finite graph $H$, which induces an enumeration $\{a_n,b_n,c_n:1\leq n\leq t\}$ of $R^H$, and let $w$ be the number of wedges contained in $S^H$, which induces an enumeration $\{a_n',b_n',c_n':1\leq n\leq w\}$ for the part $S^H$. We may assume in this enumeration that for every index $n$ the triple $(a_n,b_n,c_n)$ form a triangle, $b_n'-a_n'-c_n'$ form the wedges, and that $a_n$ is the special vertex in the triangle $(a_n,b_n,c_n)$, and that it is connected to $a_n'$.\\

Since the graph is $3$-regular and every special vertex $a_n$ is connected precisely with one wedge-point $a_n'$ (by the use of the sentence $\alpha$), we have that $t=w$. On the other hand, counting the edges conecting non-wedge points with non-special vertices,  since every non-wedge-point in $S^H$ is connected to two vertices in $R^H$ lying in different triangles (by the use of the sentence $\beta$), and every vertex in $R^H$ connects only with one vertex in $S^H$, we have $2t=4w$, which implies $t=2w$. This is only possible if $t=w=0$, contradicting that the graph $H$ contains at least one triangle by the sentence $\sigma$. 
\edem

\bc \label{cor:DrnotPSF} For every $r\geq 3$, there is an $r$-regular graph $\mathcal{D}_r$ that is not pseudofinite.
\ec
\bdem Let us use an adaptation of the construction given in Lemma \ref{Lemma:construction-D3}, to construct a family of finite graphs \{$\tilde{G}_n:n<\omega\}$, where we ensure in the step $\tilde{G}_n$ that each of the vertices $\{x_k:k\leq n\}$ has degree $r$, but keeping the triangles $T_n$ and the wedges $W_n$. This can be easily done by modifying the inductive steps and, for example, pick the smallest index $t$ such that no index of the form $x_j$ or $x_j'$ (for $j\geq t$) appears in $V(\tilde{G}_n)$, and pick the $(r-2)$ vertices $a'_{t},\ldots,a'_{t+(r-3)}$ to be connected to $a_{n+1}$ if $a_{n+1}\not\in V(G_n)$, or one less vertex if $a_{n+1}\in V(G_n)$. Similarly, from $H_{n+1}^5$ to $H_{n+1}^6=\tilde{G}_{n+1}$, we choose an index $s$ such that no element of the form $x_j$ or $x'_j$  with $j\geq s$ appears in $H_{n+1}^5$, and connect $c_{n+1}'$ with the vertices $c_s,c_{s+1},\ldots,c_{s+(r-2)}$ if $c'_{n+1}\not\in V(G_n)$, or to $c_s,c_{s+1},\ldots,c_{s+(r-3)}$ if $c'_{n+1}$ already appeared in $V(G_n)$.\\

Let $\mathcal{D}_r=\bigcup_{n<\omega}\tilde{G}_n$. By a similar argument to the one given in Proposition \ref{prop:D3notPSF}, $\mathcal{D}_r$ can be partitioned in two definable parts $R$ and $S$, where $R$ contains only triangles and $S$ contains only wedges. Furthermore, all other edges connect vertices from $R$ to vertices from $S$, and each triangle has a special vertex connected to exactly $(r-2)$ wedge-points, while every non-wedge-point contained in $S$ is connected to $(r-1)$ vertices from $R$ lying in different triangles. As in the proof of Proposition \ref{prop:D3notPSF}, all these properties can be defined with a sentence $\sigma_r$, such as

\begin{align*}
\sigma_r\ :\ &\gamma\wedge \forall x\,\exists^{=r}y(E(x,y))\wedge \exists x_1,x_2,x_3(T(x_1,x_2,x_3)\\
&\wedge \forall x(\tau(x)\to \exists!y[A(y)\wedge (x=y\vee E(x,y))])\\
&\wedge \forall x(A(x)\to \exists^{=r-2}y[A'(y)\wedge E(x,y)])\wedge \chi\ \ .
\end{align*}

Now we proceed to show that $\mathcal{D}_r$ is not pseudofinite. Suppose there is a finite graph $H$ satisfying the sentence $\sigma_r$ stating that $H$ is an $r$-regular graph, partitioned into a part $R^H$ containing triangles and a part $S^H$ containing wedges, and with the rest of the edges connecting vertices in $R^H$ with vertices in $S^H$. Moreover, every special vertex $a\in R^H$ is connected to $(r-2)$ wedge-points in $S^H$, and every vertex $b'\in S^H$ that is not a wedge-point is connected to $(r-1)$ vertices $b_{i_1},\ldots,b_{i_{r-1}}$ lying on different triangles in $R^H$.\\

Let us denote by $t$ the number of triangles and $w$ the number of wedges. Every special vertex $a_n$ in $H$ is connected precisely to $(r-2)$ different wedge-points $a_n'$, and viceversa, so if we count these edges in two different ways we obtain that $(r-2)t=(r-2)w$, which implies $t=w$. On the other hand, every non-wedge-point in $S^H$ is connected to $(r-1)$ vertices in $R^H$ lying in different triangles, and every vertex in $R^H$ that is not a special vertex of a triangle is connected to $(r-2)$ non-wedge-points in $S^H$, so we have $(r-2)t=(r-1)w=(r-1)t$. Since $r\geq 3$, the first condition implies $t=w$, while the second condition implies $t=\dfrac{r-1}{r-2}\cdot w$, which are only possible if $t=0$. This contradicts the fact that the graph $H$ contains at least one triangle.
\edem

\brmk The graphs $\mathcal{D}_r$ in Corollary \ref{cor:DrnotPSF} can be chosen to be connected. Moreover, every connected component of (the models of) $D_r$ inherits the properties used in the proof of non-pseudofiniteness and therefore satisfies the sentence $\sigma_r$. Consequently, every connected component of $D_r$ is an infinite $r$-regular graph that is not pseudofinite. In particular, for every integer $r\geq 3$, there exists a countably infinite connected $r$-regular graph that is not pseudofinite and whose only cycles are pairwise vertex-disjoint triangles.
\ermk
\section{Further remarks}

The main purpose of this note has been to clarify the scope of the results of Markhabatov and Sudoplatov concerning the pseudofiniteness of infinite regular graphs. Nevertheless, the examples constructed here suggest several directions for further investigation. In particular, the contrast between the pseudofiniteness of infinite regular trees and the non-pseudofiniteness of the graphs $D_r$ shows that regularity, even in the presence of strong restrictions on the cycles of a graph, does not guarantee pseudofiniteness. It would therefore be interesting to identify additional combinatorial or model-theoretic conditions under which an infinite graph of bounded degree is pseudofinite.\\

An approach to this problem might be through the notion of correspondence-unimodularity for definable sets (cf. \cite{Garcia-Wagner-Unimodularity}). Every pseudofinite structure is correspondence-unimodular for definable sets, but the converse does not hold in general. In fact, the counting argument used in the proof of Proposition 2.9 and Corollary 2.10 can be understood as an explicit failure of this property.\\

To see this, let $X$ and $Y$ be the definable sets of special vertices of triangles and wedge-points in $\mathcal{D}_r$, respectively. The edges connecting elements of $X$ to elements of $Y$ give rise to a correspondence with ratio $1$. On the other hand, the edges connecting non-special vertices of triangles to endpoints of wedges induce a second correspondence between $X$ and $Y$, with ratio $(r-2)/(r-1)$. Since these ratios differ, $\mathcal{D}_r$ is not correspondence-unimodular for definable sets.\\

Although correspondence-unimodularity for definable sets is a necessary condition for pseudofiniteness, it is natural to ask whether it is a sufficient condition in certain classes of infinite graphs, for example regular graphs, or graphs with bounded degree. Our examples illustrate how definable incidence relations between such configurations may impose incompatible counting conditions. It would be interesting to understand to what extent these kind of counting conditions account for any possible failure of pseudofiniteness in graphs of bounded degree.\\

More generally, the results presented in this note motivate a systematic study of pseudofiniteness in families of acyclic graphs and regular graphs of finite degree. In view of the role played by locality in the model theory of graphs of bounded degree, a particularly interesting direction would be to investigate whether finite approximability within these families can be characterized in terms of the combinatorial properties of finite-radius neighborhoods and the counting conditions imposed by their definable incidence relations. Such a characterization may provide a better understanding of the relationship between local graph structure, definable counting, and pseudofiniteness.

\bibliographystyle{plain}
\bibliography{references.bib}

\end{document}